\documentclass[12pt]{article}
\usepackage{amsmath,amssymb,amsthm}
\usepackage{tikz}
\usetikzlibrary{arrows.meta,decorations.markings}

\newtheorem{theorem}{Theorem}[section]
\newtheorem{lemma}[theorem]{Lemma}
\newtheorem{proposition}[theorem]{Proposition}
\newtheorem{corollary}[theorem]{Corollary}
\theoremstyle{definition}
\newtheorem{definition}[theorem]{Definition}
\newtheorem*{question}{Question}
\numberwithin{equation}{section}

\usepackage[hidelinks,bookmarksnumbered]{hyperref}
\hypersetup{
  pdftitle={Fake Weinstein manifolds exist},
  pdfauthor={Saibo Xu},
  pdfsubject={Liouville flows, Hamiltonian displacement, and Weinstein structures}
}

\newcommand{\R}{\mathbb R}
\newcommand{\C}{\mathbb C}
\newcommand{\T}{\mathbb T}
\newcommand{\Z}{\mathbb Z}
\newcommand{\F}{\mathbb F}
\newcommand{\tX}{\widetilde X}
\newcommand{\tZ}{\widetilde Z}
\newcommand{\tW}{\widetilde W}
\newcommand{\tPhi}{\widetilde\Phi}
\newcommand{\SH}{\operatorname{SH}}
\newcommand{\arx}[1]{\href{https://arxiv.org/abs/#1}{\texttt{arXiv:#1}}}

\title{Fake Weinstein manifolds exist}
\author{Saibo Xu}
\date{December 22, 2026}

\begin{document}

\maketitle

\begin{abstract}
We construct a 12-dimensional Liouville manifold of finite type diffeomorphic to a subcritical Weinstein manifold but not symplectomorphic to any Weinstein manifold. This answers a question of Cieliebak.
\end{abstract}

\section{Introduction}

For a Weinstein manifold of dimension $2n$, every critical point of the defining Morse function has index at most $n$. Recall that a smooth function is \emph{exhausting} if it is proper and bounded below.
Cieliebak asked the following question.

\begin{question}[{Cieliebak \cite[Question~3.5]{Cie}}]
Is every $2n$-dimensional Liouville manifold admitting an exhausting Morse function with all critical points of index at most $n$ symplectomorphic to a Weinstein manifold?
\end{question}

We answer this question in the negative.

\begin{theorem}\label{thm:example}
Let $M_A$ be the mapping torus of the automorphism
$A=\left(\begin{smallmatrix}2&1\\1&1\end{smallmatrix}\right)$ of $\T^2=\R^2/\Z^2$. There exists a 12-dimensional Liouville manifold $(X,\lambda_0)$ of finite type diffeomorphic to $T^*M_A\times\C^3$ such that $(X,d\lambda_0)$ is not symplectomorphic to any Weinstein manifold.
\end{theorem}

\begin{definition}[{after Chaidez \cite[Conjecture~4]{Cha}}]\label{def:fake}
A Liouville manifold $(X,\lambda)$ is a \emph{fake Weinstein manifold} if $X$ is diffeomorphic to a Weinstein manifold but $(X,d\lambda)$ is not symplectomorphic to any Weinstein manifold.
\end{definition}

The standard Weinstein structure on $T^*M_A\times\C^3$ is subcritical, with handle indices at most three. Thus Theorem~\ref{thm:example} gives a fake Weinstein manifold.

Our example is $X=W\times E$. Here $W$ is the four-dimensional Liouville manifold of Geiges and Mitsumatsu \cite{Gei,Mit}, diffeomorphic to $M_A\times\R$. Since $H_3(W;\Z)\cong\Z$, the manifold $W$ admits no Weinstein structure. However, $W\times\C$ is symplectomorphic to a flexible Weinstein manifold \cite[Theorem~1.1]{EOY}. For the second factor we take McLean's exotic Stein manifold $E$ \cite{McL}, diffeomorphic to $\R^8$ and with nonzero symplectic homology.

The Liouville flow of our example winds around the base
circle of $M_A$ at a constant speed. If a Weinstein structure is given, the winding of backward trajectories starting in a fixed compact set is uniformly bounded (Lemma~\ref{lem:bounded}).
Our key observation is that for any hypothetical Weinstein structure, a nondisplaceable compact set in the cover obtained by unwrapping this circle will imply arbitrarily large winding in negative time.
(Proposition~\ref{prop:criterion}).

\subsection{Acknowledgments}

I thank John Pardon for helpful discussions and for suggesting the closed one-form formulation of Proposition~\ref{prop:criterion}.
I also thank Mark McLean, who happened to be sitting next to me one afternoon and told me about his thesis. His work inspired this example. I thank Mohammed Abouzaid and Radu Laza for endorsing this submission to the arXiv. I learned of the problem from Julian Chaidez's \emph{Student Learning Guide}.

I gratefully thank Mohammed Abouzaid and Radu Laza for endorsing this submission to arXiv.

\subsection{AI disclosure}
OpenAI GPT-6 was used by the author to check the correctness of proofs, ensure academic rigor of writing and improve the lexical precision. I also thank GPT-6 for helping me collect the reference that might be useful. The idea of the proof and the manifold construction is originally due to the author.

\section{An obstruction from a closed one-form}\label{sec:criterion}

A \emph{Liouville manifold} $(M,\lambda)$ has symplectic form $\omega=d\lambda$ and complete Liouville vector field $Z$ defined by $\iota_Z\omega=\lambda$. We require an exhaustion by compact \emph{Liouville domains}, along whose boundaries $Z$ points strictly outwards. We say $(M,\lambda)$ is of \emph{finite type} if it is the completion of a compact Liouville domain.

A \emph{Weinstein manifold} is a Liouville manifold with an exhausting Morse function $\phi$ for which $Z$ is gradient-like. We use only that $d\phi(Z)>0$ away from the critical points of $\phi$.

\begin{definition}\label{def:nondisplaceable}
A compact subset $K$ of a symplectic manifold $(M,\omega)$ is \emph{nondisplaceable} if $\varphi_1(K)\cap K\ne\varnothing$ for every Hamiltonian isotopy $(\varphi_t)_{0\le t\le1}$ of $M$ starting at the identity.
\end{definition}

In this paper we take $\iota_{X_H}\omega=-dH$. One may equivalently require compact support by cutting off the Hamiltonian outside a neighborhood of the compact trace of $K$.
Thus a displacement in an open subset of $M$ gives one in $M$ by extension by zero.

\begin{proposition}\label{prop:criterion}
Let $X$ be a Liouville manifold with Liouville vector field $Z_X$.
Let $du$ be a closed $1$-form on $X$, and let $\tX\to X$ be a covering space over which $du$ has a primitive $u$.
If $du(Z_X)>0$ everywhere and $\tX$ has a nondisplaceable compact set, then $X$ is not symplectomorphic to any Weinstein manifold.
\end{proposition}

\begin{lemma}\label{lem:bounded}
Let $(M,\lambda,\phi)$ be a Weinstein manifold with Liouville vector field $Z$. Given a closed one-form $\alpha$ on $M$ and a compact set $Q\subset M$, there is a constant $C<\infty$ such that $\bigl|\int_\gamma\alpha\bigr|\le C$ for every integral curve $\gamma:[0,T]\to M$ of $Z$ with $\gamma(T)\in Q$.
\end{lemma}

\begin{proof}
Since $\phi\circ\gamma$ is nondecreasing, $\gamma$ lies in the compact set $B=\{\phi\le\max_Q\phi\}$. It contains finitely many critical points. Cutting off local primitives in disjoint balls gives a smooth $f$ with $df=\alpha$ near those points. Hence $|(\alpha-df)(Z)|\le c\,d\phi(Z)$ on $B$ by compactness. Integration gives
\[
 \left|\int_\gamma\alpha\right|
 \le c\bigl(\max_B\phi-\min_B\phi\bigr)+\max_B f-\min_B f .\qedhere
\]
\end{proof}

\begin{lemma}[{cf.~\cite[Proposition~3.2]{EOY}}]
\label{lem:comparison}
Let $\lambda_0,\lambda_1$ be primitives of $\omega$ on a
symplectic manifold $(M,\omega)$ with complete Liouville
flows $\Phi_i^t$. Then there exists a symplectomorphism
$\psi:M\to M$ isotopic to the identity such that
$\psi^*\lambda_1-\lambda_0$ is exact.
Moreover, if $\lambda_1-\lambda_0$ is exact, then
$\Phi_0^t\circ\Phi_1^{-t}$ is a Hamiltonian isotopy.
\end{lemma}

\begin{proof}
Since $(\Phi_i^t)^*\omega=e^t\omega$, each $\Psi_t$ is
symplectic. Write $\beta=\lambda_1-\lambda_0$ and let
$V_t$ generate $\Psi_t$. Differentiating
$\Psi_t\circ\Phi_1^t=\Phi_0^t$ yields
$V_t=Z_0-(\Psi_t)_*Z_1$, where $Z_i$ generates $\Phi_i^t$.
Hence
\[
 \Psi_t^*(\iota_{V_t}\omega)
 =\Psi_t^*\lambda_0-\lambda_1
 =-e^t(\Phi_1^{-t})^*\beta.
\]
Therefore, $\Psi_t$ is Hamiltonian if $\beta$ is exact.
Adding $\Psi_t^*\beta+\beta$ to both sides of the last
equality and passing to cohomology gives
\[
 [\Psi_t^*\lambda_1-\lambda_0]=(2-e^t)[\beta],
\]
since both maps are isotopic to the identity.
Taking $t=\log 2$ immediately proves the claim.
\end{proof}

\begin{proof}[Proof of Proposition~\ref{prop:criterion}]
Write $\lambda_0$ for the Liouville form of $X$ and $\pi:\tX\to X$
for the covering map. Suppose a symplectomorphism pulls back a Weinstein structure to
$(X,\mu,h)$ with $d\mu=d\lambda_0$. By Lemma~\ref{lem:comparison}, there exists a
symplectomorphism $\psi:X\to X$ such that
$\psi^*\mu-\lambda_0$ is exact. Then
$(\lambda_1,\phi)=(\psi^*\mu,h\circ\psi)$ is a Weinstein structure with $\lambda_1-\lambda_0$ exact.

Let $\tZ_i$ and $\tPhi_i^t$ be the Liouville vector fields and flows of $\pi^*\lambda_i$. In particular, $\tZ_0$ is the lift of $Z_X$. By Lemma~\ref{lem:comparison}, $\tPhi_0^t\circ\tPhi_1^{-t}$ is Hamiltonian.

Fix a compact nondisplaceable set $K\subset\tX$ and choose a compact Liouville domain $B\subset X$ for $\lambda_0$ containing $\pi(K)$. Since $Z_X$ points strictly outwards along $\partial B$, its backward flow maps $B$ into itself. Due to compactness,
\[
    \varepsilon:=\min_B du(Z_X)>0.
\]
For each $T>0$, nondisplaceability gives $x,y\in K$ with
$\tPhi_0^T(\tPhi_1^{-T}(x))=y$. Thus
\begin{equation}\label{eq:meet}
                 z=\tPhi_1^{-T}(x)=\tPhi_0^{-T}(y).
\end{equation}

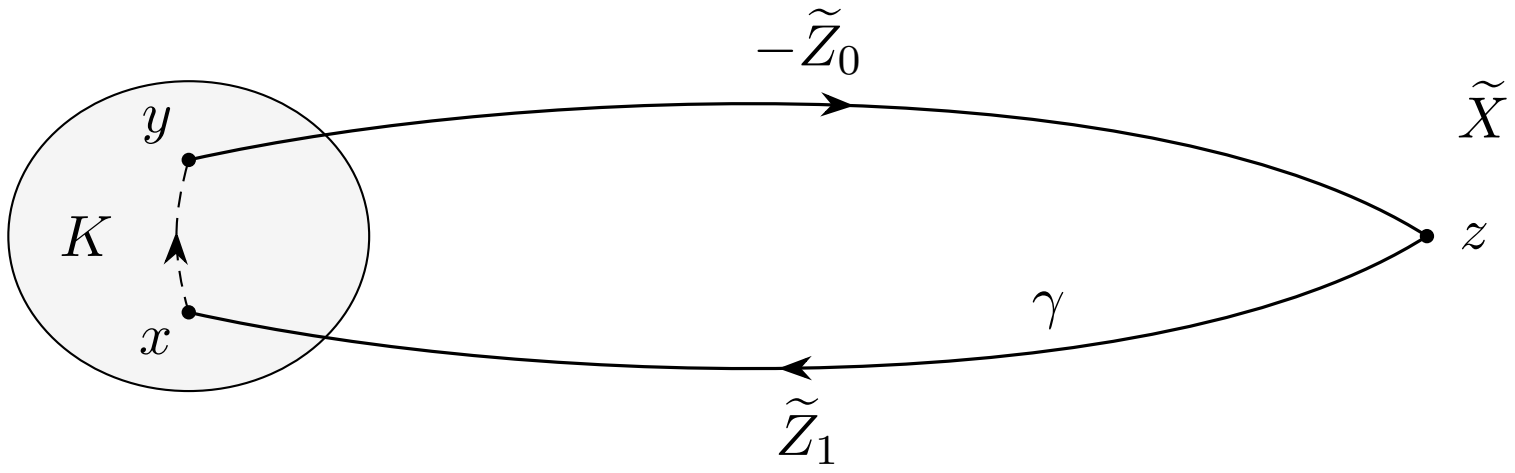
\begin{figure}[!b]
\centering
\begin{tikzpicture}[x=1.17cm,y=.84cm,>=Stealth,
  arr/.style={postaction={decorate},decoration={markings,
    mark=at position .53 with {\arrow{Stealth[length=2.2mm,width=1.6mm]}}}},
  every node/.style={font=\small}]
 \coordinate (X) at (0,-.60);
 \coordinate (Y) at (0,.60);
 \coordinate (Z) at (7,0);
 \draw[thin,fill=black!4] (0,0) ellipse (1.02 and 1.22);
 \node at (-.58,0) {$K$};
 \draw[thin,densely dashed,arr] (X) to[bend left=16] (Y);
 \draw[semithick,arr] (Y) .. controls (2,1.22) and (5.5,1.33) .. (Z);
 \draw[semithick,arr] (Z) .. controls (5.5,-1.33) and (2,-1.22) .. (X);
 \node[above=2pt] at (3.5,1.02) {$-\tZ_0$};
 \node[below=2pt] at (3.5,-1.02) {$\tZ_1$};
 \node[above=1pt] at (4.86,-.94) {$\gamma$};
 \foreach \v in {X,Y,Z} \fill (\v) circle (1.35pt);
 \node[above left=-1pt] at (Y) {$y$};
 \node[below left=-1pt] at (X) {$x$};
 \node[right=2pt] at (Z) {$z$};
 \node at (7.32,1.00) {$\tX$};
\end{tikzpicture}
\caption{The loop in $\tX$. The dashed path from $x$ to $y$ may leave $K$.}
\label{fig:loop}
\end{figure}

Note that the arc $\gamma(t)=\tPhi_1^t(z)$, $0\le t\le T$, projects to an integral curve of the Liouville vector field of $\lambda_1$ ending in $\pi(K)$. By Lemma~\ref{lem:bounded}, uniformly in $T$,
\[
    \left|\int_\gamma du\right|
    =\left|\int_{\pi\circ\gamma}du\right|\le C .
\]

Follow the isotopy from $x$ to $y$, then $-\tZ_0$ for time $T$ to $z$, and return along $\gamma$ (Figure~\ref{fig:loop}).
The second arc projects into $B$, so $u$ decreases along it at a rate of at least $\varepsilon$.
Since $du$ is exact on $\tX$,
\begin{equation}\label{eq:loop}
 0=\underbrace{u(y)-u(x)}_{\le\,\max_K u-\min_K u}
   +\underbrace{u(z)-u(y)}_{\le\,-\varepsilon T}
   +\underbrace{\int_\gamma du}_{\le\,C} .
\end{equation}
Note that the right-hand side is negative for sufficiently large $T$, giving a contradiction.
\end{proof}

\section{Construction of the example}\label{sec:application}

Write $\SH$ for symplectic homology over $\F_2$ in the class of
contractible loops, with grading omitted. We take $(E,\lambda_E)$
to be McLean's finite-type Stein manifold $K_4$, diffeomorphic to
$\R^8$ with $\SH(E)\ne0$ \cite[Sections~3.1--3.2 and the end of Section~7]{McL}.

Let $A=\left(\begin{smallmatrix}2&1\\1&1\end{smallmatrix}\right)$ and let $\rho=\frac{3+\sqrt5}{2}$ be its larger eigenvalue.
Choose independent constant $1$-forms $\theta_1,\theta_2$ on $\T^2$ with
$A^*\theta_1=\rho^{-1}\theta_1$ and $A^*\theta_2=\rho\theta_2$.
Writing a covector as $p_1\theta_1+p_2\theta_2$, we obtain the
canonical $1$-form $\lambda_{\rm can}=p_1\theta_1+p_2\theta_2$. Set
\[
       P=T^*\T^2\times E,\qquad \lambda_P=\lambda_{\rm can}+\lambda_E,
\]
where we pull back both forms by the projections. Extending the
cotangent lift of $A$ by the identity on $E$ gives
\[
       g(q,p_1,p_2,e)=(Aq,\rho p_1,\rho^{-1}p_2,e).
\]
It preserves $\lambda_P$ and the open set $\tX=\{p_1>0\}\subset P$.
In the coordinates
\[
       u=\frac{\log p_1}{\log\rho},\qquad w=p_1p_2,
\]
we have $g(q,u,w,e)=(Aq,u+1,w,e)$. The action is free and properly
discontinuous. Let $\pi:\tX\to X=\frac{\tX}{\langle g\rangle}$ be the quotient map and define $\lambda_0$ by $\pi^*\lambda_0=\lambda_P|_{\tX}$.
Let
\[
 \tW=\{(q,p_1,p_2)\in T^*\T^2:p_1>0\}
     =\T^2\times(0,\infty)\times\R
\]
and let $W$ be its quotient by the cotangent lift of $A$. The form $\lambda_{\rm can}$ descends to a form $\lambda_W$ on $W$. Since $g$ acts trivially on $E$, we have $\tX=\tW\times E$ and $(X,\lambda_0)=(W\times E,\lambda_W+\lambda_E)$.
Identifying $b$ with $u$ gives a diffeomorphism
\[
 W\cong M_A\times\R,\qquad
 M_A=\frac{(\T^2\times\R)}{(q,b)\sim(Aq,b+1)}.
\]
Fiber dilation sends $w$ to $e^{2t}w$, so $W$ is the completion of $\{|w|\le1\}$. This is the Geiges--Mitsumatsu construction \cite{Gei,Mit} in cotangent coordinates \cite[Section~2.3]{CLMM}.

For a Morse function $f$ on $M_A$, the function $f+w^2$ is exhausting on $W$ with all critical points of index at most three. By Eliashberg, Ogawa and Yoshiyasu \cite[Theorem~1.1]{EOY}, $W\times\C$ is therefore
symplectomorphic to a flexible Weinstein manifold.

Let $Z_E$, $Z_P$ and $Z_0$ denote the corresponding Liouville vector fields of $\lambda_E$, $\lambda_P$ and $\lambda_0$, respectively. Restrict $Z_P$ to $\tX$, then it gives the lift of $Z_0$,
\begin{equation}\label{eq:drift}
 \tZ_0=p_1\partial_{p_1}+p_2\partial_{p_2}+Z_E,\qquad
 du(\tZ_0)=\frac{1}{\log\rho}.
\end{equation}
Since $Z_E$ is complete and fiber dilation preserves $\tX$, both $Z_P$ and $Z_0$ are complete.

Choose a smooth exhausting function $\phi_E$ constant on the compact Liouville domain defining $E$ and with positive radial derivative on the open cylindrical end. For $X$ and $P$ respectively, set
\[
 \begin{aligned}
 F   &=w^2+\phi_E,&
 dF(Z_0)&=4w^2+d\phi_E(Z_E),\\
 F_P &=p_1^2+p_2^2+\phi_E,&
 dF_P(Z_P)&=2(p_1^2+p_2^2)+d\phi_E(Z_E).
 \end{aligned}
\]
Both functions are exhausting. Let $E_0\subset E$ be the
compact Liouville domain on which $\phi_E$ is constant.
Then $dF(Z_0)\ge 0$, with equality on $\{w=0\}\times E_0$. Thus for any $a>\min_X F$, the sublevel set $X_a=\{F\le a\}$ is a compact Liouville domain.
For any $c>a$, the function $dF(Z_0)$ has a positive
minimum on the compact set $\{a\le F\le c\}$. Hence every point outside $X_a$ reaches $\partial X_a$ in finite backward time, exactly once. Since $Z_0$ is complete, its flow defines a diffeomorphism
\[
    \Phi:[0,\infty)\times\partial X_a
    \longrightarrow \{F\ge a\},
    \qquad
    (t,x)\longmapsto \Phi_0^t(x),
\]
satisfying $\Phi^*\lambda_0=e^t\lambda_0|_{\partial X_a}$. Thus $X$ is the completion of $X_a$. Then the same argument applied to $F_P$ and $Z_P$ shows that $P$ is the completion of any sufficiently large sublevel set of $F_P$.

Translation in $\C$ displaces any given compact subset of $\tW\times\C$. We now show that $\tW\times E$ contains a compact nondisplaceable set.

\begin{lemma}\label{lem:ambient}
$P=T^*\T^2\times E$ contains a compact nondisplaceable set.
\end{lemma}

\begin{proof}
Oancea's K\"unneth formula \cite[Theorem~A(a)]{Oan} gives
\begin{equation}\label{eq:sh}
 \SH(P)\cong\SH(T^*\T^2)\otimes_{\F_2}\SH(E)\ne0 .
\end{equation}
Indeed, $\SH(E)\ne0$ by McLean's construction. By Abbondandolo and Schwarz \cite{ASch}, $\SH(T^*\T^2)$ is the homology of the space of contractible loops in $\T^2$. Evaluation at zero is a left inverse to the inclusion of the constant loops, so this homology is nonzero.

Choose large sublevels $P_0\subset\operatorname{int}P_1$ of $F_P$, both with completion $P$. If $P_0$ were displaceable in $P$,
Cieliebak and Oancea \cite[Theorem~9.11(a)]{CO} applied to $(P_1,P_0)$ would give $\SH(P_0)=0$, contradicting $\SH(P_0)\cong\SH(P)\ne0$.
\end{proof}

\begin{corollary}\label{cor:cover}
$\tX=\{p_1>0\}\subset P$ contains a compact nondisplaceable set.
\end{corollary}

\begin{proof}
Let $K_0\subset P$ be a compact nondisplaceable set given by Lemma~\ref{lem:ambient}. The translation
\[
 \tau_s(q,p_1,p_2,e)=(q,p_1+s,p_2,e)
\]
is symplectic since $\tau_s^*\lambda_P=\lambda_P+s\theta_1$ and
$d\theta_1=0$. For $s>-\min_{K_0}p_1$, the set $K=\tau_s(K_0)$ lies in $\tX$. It is nondisplaceable in $P$ by conjugation, hence also in $\tX$ by the observation after Definition~\ref{def:nondisplaceable}.
\end{proof}

\begin{proof}[Proof of Theorem~\ref{thm:example}]
We have shown that $(X,\lambda_0)$ is of finite type. The forms $\rho^b\theta_1,\rho^{-b}\theta_2,db$ descend to a coframe on $M_A$, so $T^*M_A$ is trivial as a vector bundle. Since $E$ is diffeomorphic
to $\R^8$, we obtain diffeomorphisms
\[
           X\cong M_A\times\R^9\cong T^*M_A\times\C^3.
\]
Since $u\circ g=u+1$, the form $du$ descends to a closed one-form on $X$ whose pullback to $\tX$ has primitive $u$. By~\eqref{eq:drift}, $du(Z_0)=\frac{1}{log\rho}>0$ everywhere. Corollary~\ref{cor:cover} gives a compact nondisplaceable set in $\tX$, so Proposition~\ref{prop:criterion} applies, then the proof is finished.
\end{proof}

\section{Future work}

\paragraph{Vanishing symplectic homology.}
Let $Y$ be a finite-type Weinstein manifold diffeomorphic to $\R^8$ with $\SH(Y)=0$. Then $\SH(T^*\T^2\times Y)=0$ by Oancea's formula.
Can $\tW\times Y$ still contain a compact nondisplaceable set? If so, $W\times Y$ would be a fake Weinstein manifold by Proposition~\ref{prop:criterion}.

\paragraph{Simply connected examples.}
Is there a simply connected fake Weinstein manifold of finite type in dimension twelve? The $1$-form in Proposition~\ref{prop:criterion} cannot be exact on $X$. Indeed, a primitive would attain a minimum on any compact Liouville domain, yet would strictly decrease along the backward flow, which stays in the domain. Can Floer theory detect an obstruction on $X$ itself?

\paragraph{Wrapped Fukaya category.}
For a finite-type Weinstein manifold, the open--closed map for the wrapped Fukaya category hits the unit in symplectic cohomology \cite[Theorem~1.4]{CDGG}.
Does the open--closed map for $\mathcal W(X)$ hit the unit? For $W$, Cieliebak, Lazarev, Massoni and Moreno \cite[Theorem~1]{CLMM} show that the unit lies outside the image for the subcategory generated by the Lagrangian cylinders over simple closed orbits of the suspension flow on $M_A$. Ganatra, Pardon and Shende \cite[Theorem~1.5]{GPS} construct a fully faithful functor
\[
   \mathcal W(W)\otimes\mathcal W(E)\hookrightarrow\mathcal W(X).
\]
Full faithfulness does not imply that products of these cylinders with objects of $\mathcal W(E)$ generate $\mathcal W(X)$. The question concerns the image of the map for the whole category.


\begin{thebibliography}{10}
\footnotesize\raggedright
\setlength{\itemsep}{4pt}
\setlength{\parskip}{0pt}

\bibitem{ASch}
A.~Abbondandolo and M.~Schwarz.
\newblock On the {Floer} homology of cotangent bundles.
\newblock {\em Comm. Pure Appl. Math.}, 59:254--316, 2006.
\newblock \arx{math/0408280}.

\bibitem{Cha}
J.~Chaidez.
\newblock
  {\href{https://julianchaidez.net/materials/learning_guide.pdf}{Student
  Learning Guide}}.
\newblock p.~2, Conjecture~4.

\bibitem{CDGG}
B.~Chantraine, G.~Dimitroglou Rizell, P.~Ghiggini, and R.~Golovko.
\newblock Geometric generation of the wrapped {Fukaya} category of
  {Weinstein} manifolds and sectors.
\newblock \arx{1712.09126}.

\bibitem{Cie}
K.~Cieliebak.
\newblock {\href{https://celebratio.org/Eliashberg_Y/article/1193/}{Stein and
  Weinstein manifolds 35 years since Y.~Eliashberg's work}}.
\newblock Celebratio Mathematica, 2024.
\newblock Question~3.5.

\bibitem{CLMM}
K.~Cieliebak, O.~Lazarev, T.~Massoni, and A.~Moreno.
\newblock {Floer} theory of {Anosov} flows in dimension three.
\newblock \arx{2211.07453}.

\bibitem{CO}
K.~Cieliebak and A.~Oancea.
\newblock Symplectic homology and the {Eilenberg--Steenrod} axioms.
\newblock {\em Algebr. Geom. Topol.}, 18:1953--2130, 2018.
\newblock \arx{1511.00485}.

\bibitem{EOY}
Y.~Eliashberg, N.~Ogawa, and T.~Yoshiyasu.
\newblock Stabilized convex symplectic manifolds are {Weinstein}.
\newblock {\em Kyoto J. Math.}, 61:323--337, 2021.
\newblock \arx{2003.12251}.

\bibitem{GPS}
S.~Ganatra, J.~Pardon, and V.~Shende.
\newblock Sectorial descent for wrapped {Fukaya} categories.
\newblock \arx{1809.03427}.

\bibitem{Gei}
H.~Geiges.
\newblock {\href{https://doi.org/10.1112/blms/27.3.278}{Examples of symplectic
  4-manifolds with disconnected boundary of contact type}}.
\newblock {\em Bull. London Math. Soc.}, 27:278--280, 1995.

\bibitem{McL}
M.~McLean.
\newblock {Lefschetz} fibrations and symplectic homology.
\newblock {\em Geom. Topol.}, 13:1877--1944, 2009.
\newblock \arx{0709.1639}.

\bibitem{Mit}
Y.~Mitsumatsu.
\newblock {\href{https://doi.org/10.5802/aif.1500}{Anosov flows and non-Stein
  symplectic manifolds}}.
\newblock {\em Ann. Inst. Fourier (Grenoble)}, 45:1407--1421, 1995.

\bibitem{Oan}
A.~Oancea.
\newblock The {K\"unneth} formula in {Floer} homology for manifolds with
  restricted contact type boundary.
\newblock {\em Math. Ann.}, 334:65--89, 2006.
\newblock \arx{math/0403376}.

\end{thebibliography}
\end{document}